\documentclass[manyauthors]{fundam}
\usepackage[T1]{fontenc}
\usepackage[utf8]{inputenc}
\usepackage{amssymb,microtype,cite}
\usepackage{tikz}
\usetikzlibrary{arrows.meta}
\usepackage[hidelinks,unicode,hyperfootnotes=false]{hyperref}
\usepackage{coronas}
\hypersetup{
  pdftitle={Minimum certified dominating sets in subdivided corona graphs},
  pdfauthor={Marek Gałązka and Hanna Wdowicka},
  pdfsubject={Manuscript for Fundamenta Informaticae},
  pdfkeywords={certified domination, subdivided corona, b-matching, minimum cut, polynomial-delay enumeration, counting complexity, MSC 05C69, 05C85, 68Q17, 68Q25, 68R10}
}

\begin{document}

\title{Minimum certified dominating sets in subdivided corona graphs}
\author{Marek Gałązka\corresponding\\
Faculty of Mathematics and Computer Science\\
Adam Mickiewicz University\\
Poznań, Poland\\
\href{mailto:galazka@amu.edu.pl}{galazka@amu.edu.pl}
\and Hanna Wdowicka\\
Department of Statistics\\
Poznań University of Economics and Business\\
Poznań, Poland\\
\href{mailto:hanna.wdowicka@ue.poznan.pl}{hanna.wdowicka@ue.poznan.pl}}
\maketitle
\runninghead{M. Gałązka, H. Wdowicka}{Certified domination in subdivided coronas}
\address{Marek Gałązka, Faculty of Mathematics and Computer Science, Adam Mickiewicz University, ul. Uniwersytetu Poznańskiego 4, 61-614 Poznań, Poland. \href{mailto:galazka@amu.edu.pl}{galazka@amu.edu.pl}}

\begin{abstract}
Let $G$ be obtained by attaching $r_v\ge1$ leaves to each vertex $v$ of a base graph $H$ and subdividing every edge once. A dominating set is certified if no member has exactly one neighbour outside it. We prove that the certified domination number $\cer(G)$ equals the number of attached leaves plus the minimum cost of a base-vertex subset. Each chosen $v$ costs $b_v=r_v+1$, and each edge with neither end chosen costs one. The minimising subsets correspond bijectively to the minimum certified dominating sets. For bipartite $H$, the minimum cost equals the maximum size of a simple $\mathbf b$-matching. Given the construction, a min-cut formulation yields one optimum in polynomial time and lists all optima with linear delay after a single maximum flow. Exact counting is $\#\mathrm P$-complete for bipartite bases when leaf counts are part of the input. With one leaf per vertex, computing $\cer(G)$ is NP-hard even for planar cubic bases. In this one-leaf case, the numbers of minimum sets for path and cycle bases of order $n$ are the Fibonacci number $F_n$ and the Lucas number $L_n$, respectively.
\end{abstract}


\section{Introduction}\label{sec:introduction}

\begin{figure}[!htbp]
\centering
\begin{tikzpicture}[x=.85cm,y=.72cm,
  every node/.style={font=\small},
  vertex/.style={draw=black,line width=.7pt,inner sep=0pt,minimum size=6pt,fill=white},
  arm/.style={circle,vertex},junction/.style={rectangle,vertex},
  edge/.style={draw=black!75,line width=.7pt}]
  \foreach \offset/\panel/\heading in {0/1/{(a) Four marks},5.05/2/{(b) Five marks},10.10/3/{(c) Five marks}} {
    \begin{scope}[xshift=\offset cm]
      \node at (2,2.68) {\heading};
      \draw[edge] (0,0)--(4,0);
      \foreach \pos/\vertexIndex in {0/1,2/2,4/3} {
        \draw[edge] (\pos,0)--(\pos,2);
        \node[junction] at (\pos,0) {};
        \node[arm,fill=black] at (\pos,1) {};
        \node[arm] at (\pos,2) {};
        \node[below=3pt] at (\pos,0) {$v_{\vertexIndex}$};
      }
      \node[arm] at (1,0) {};
      \node[arm] at (3,0) {};
      \ifnum\panel<3
        \node[junction,fill=black] at (2,0) {};
      \fi
      \ifnum\panel=1
        \draw[line width=.7pt] (2,1) circle[radius=6.7pt];
      \fi
      \ifnum\panel=2
        \node[arm,fill=black] at (2,2) {};
      \fi
      \ifnum\panel=3
        \node[arm,fill=black] at (1,0) {};
        \node[arm,fill=black] at (3,0) {};
      \fi
    \end{scope}
  }
\end{tikzpicture}
\caption{Each square has an arm with a middle vertex and a tip. Filled symbols are marked. Panels (b) and (c) show the two smallest solutions.}
\label{fig:start}
\end{figure}
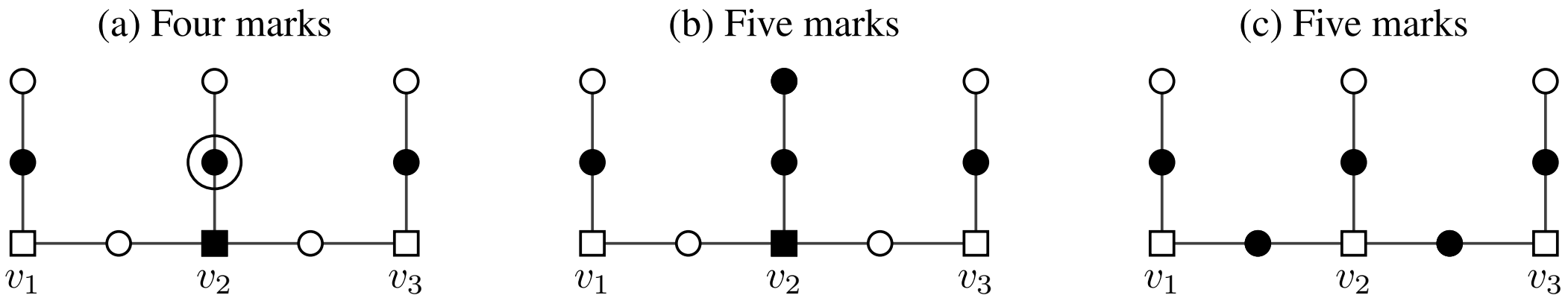

In Figure~\ref{fig:start}(a) every unmarked vertex has a marked neighbour, but the circled vertex has only one unmarked neighbour. If each marked vertex must have either zero or at least two unmarked neighbours, a fifth mark is necessary. It can be added at the tip in~(b), or the five marks can be placed as in~(c), leaving all the squares unmarked. In both solutions the marked squares determine all other marks. We prove that this property extends to every base graph and characterize the choices of base vertices that give a smallest set.

The first condition says that the marked vertices form a \emph{dominating set}. Dettlaff et al.~\cite{Dettlaff2020} call such a set \emph{certified} if the second condition also holds. In the example, omitting an arm middle would force its tip to be marked with exactly one unmarked neighbour~\cite[Observation 3.1]{Dettlaff2020}. All three middles are therefore marked, and each square has the same status as its tip. Leaving all squares unmarked forces both marks between squares. Choosing a square forces its tip, and only the central square reaches both vertices between squares. This gives exactly the two solutions shown.

Replace the three squares in a row by any nonempty finite simple graph $H$, the \emph{base}. Attach $r_v\ge1$ new leaves to each vertex $v$, and then \emph{subdivide} every edge, including each new leaf edge, by inserting one vertex between its ends. We call the result the \emph{subdivided corona} $G(H,\mathbf r)$, where $\mathbf r=(r_v)_{v\in V(H)}$. Write $G(H)$ when every $r_v=1$. The arms still force marks locally. What couples the choices at different base vertices is the cost of leaving both ends of a base edge unmarked.

Earlier work shows how many marks suffice for several bases. With one leaf per base vertex, Durai Raj, Shiji Kumari and Anto determined the minimum size for stars with at least two leaves, paths and cycles~\cite[Theorems 3.2, 3.4 and 3.5]{Durai2021}. For a path base on $n\ge2$ vertices they obtain the value $2n-1$. Our description shows that $F_n$ minimum sets attain it, where $F_n$ is the $n$th Fibonacci number. For a cycle base the corresponding count is the Lucas number $L_n$ (Corollary~\ref{cor:counts}). Thus even for a path the list of smallest sets grows exponentially with the size of the base.

A related question is how much certification costs. Write $\gamma(J)$ and $\cer(J)$ for the minimum sizes of a dominating set and a certified dominating set of $J$, respectively. Dettlaff et al.~\cite{Dettlaff2019} studied when the two agree, and Cabrera-Martínez~\cite{Cabrera2025} characterized the trees with equality. For our connected bases, Miotk identified the equality cases $H=K_1$ and $H=K_2$ and the unique minimum certified set in each case~\cite[Corollary 2.1 and Theorem 2.2]{Miotk2025}.

Our four main results concern the structure, construction and number of the smallest sets.
\begin{itemize}
\item \emph{Which choices determine all smallest sets?} Charge $r_v+1$ for each chosen base vertex $v$ and one unit for each base edge with neither end chosen. Each cheapest choice extends uniquely to a smallest set, and every smallest set occurs. Its size is this cost plus the number of attached leaves (Theorem~\ref{thm:reduction}). Comparing the two minima gives $\gamma=\cer$ exactly when the base edges are pairwise disjoint (Corollary~\ref{cor:equality}).
\item \emph{When can we find or list them efficiently?} Given the construction and a bipartite base, one maximum-flow computation gives a smallest set in polynomial time. We then list them all with a delay between consecutive sets that is linear in the input size (Section~\ref{sec:flow}). Computing even the minimum size is NP-hard for planar cubic bases with one attached leaf per vertex (Proposition~\ref{prop:hardness}).
\item \emph{When is marking every inserted vertex optimal?} This happens precisely when each base vertex $v$ has degree at most $r_v+1$. The smallest sets then correspond one for one to the subsets of the vertices attaining that bound in which no two vertices are adjacent (Theorem~\ref{thm:degree}). This gives exact counts for paths and cycles (Corollary~\ref{cor:counts}).
\item \emph{How hard is it to count them?} Even for bipartite bases, exact counting is $\#\mathrm P$-complete when the leaf counts are part of the input. We transform each bipartite graph into an instance with exactly as many minimum sets as the original graph has sets of pairwise nonadjacent vertices (Proposition~\ref{prop:counting}).
\end{itemize}

\section{Choosing vertices in the base}

Suppose we know which base vertices are marked in a minimum certified dominating set. As in Figure~\ref{fig:start}, the middle vertex of every arm must be marked. A base edge with neither end marked also forces a mark on the vertex inserted into that edge. We will show that the marked base vertices determine the whole set.

Before subdivision, attaching one leaf per vertex gives the corona product of $H$ and $K_1$ introduced by Frucht and Harary~\cite{Frucht1970}. Variable leaf counts give a corona as defined by Miotk~\cite[Section 1]{Miotk2025}. The order of the operations distinguishes $G(H,\mathbf r)$ from the subdivision-vertex and subdivision-edge coronae of Lu and Miao~\cite{LuMiao2016}. They subdivide the base first and leave the edges to the attached copies unsubdivided. De Jesús Sánchez et al.~\cite{DeJesus2026} study two different rules on subdivided graphs. One requires every vertex to have a chosen neighbour. The other requires each unchosen vertex to have a prescribed minimum number of chosen neighbours.

Throughout, $n=|V(H)|$ and $m=|E(H)|$. Our remaining graph notation follows Diestel~\cite{Diestel2017}. Let $X\subseteq V(H)$ be a proposed choice of marked base vertices. Write $H-X$ for the graph left after deleting $X$ and every edge with an end in $X$. Each $v\in X$ accounts for itself and its $r_v$ leaves, at a cost of $b_v=r_v+1$. Write $\mathbf b=(b_v)_{v\in V(H)}$. Charging one further unit for each base edge missed by $X$ gives the cost
\begin{equation}\label{eq:objective}
 f_{\mathbf b}(X)=\sum_{v\in X} b_v+|E(H-X)|.
\end{equation}

To turn $X$ into a marking, label the leaf on arm $i$ at $v$ by $\ell_{v,i}$ and its middle vertex by $u_{v,i}$, for $1\le i\le r_v$. There are $R=\sum_{v\in V(H)}r_v$ such middle vertices, and all must be marked. Mark them together with $X$ and the leaves attached to $X$. For each base edge $e$, write $w_e$ for its inserted vertex. Mark $w_e$ precisely when neither end of $e$ is in $X$. Define $\Phi(X)$ to be the resulting vertex set. In symbols,
\begin{equation}\label{eq:canonical}
\begin{aligned}
 \Phi(X)={}&\{u_{v,i}\mid v\in V(H),\ 1\le i\le r_v\}\ \cup\ X\\
 &{}\cup\{\ell_{v,i}\mid v\in X,\ 1\le i\le r_v\}
       \ \cup\ \{w_e\mid e\in E(H-X)\}.
\end{aligned}
\end{equation}

\begin{theorem}\label{thm:reduction}
For every base $H$ and all integers $r_v\ge1$,
\begin{equation}\label{eq:reduction}
\cer(G(H,\mathbf r))=R+\min_{X\subseteq V(H)} f_{\mathbf b}(X).
\end{equation}
The map $X\mapsto \Phi(X)$ is a bijection from the minimisers of $f_{\mathbf b}$ onto the minimum certified dominating sets of $G(H,\mathbf r)$.
\end{theorem}
\begin{proof}
Let $D$ be a certified dominating set. If $u_{v,i}$ were omitted, domination would force its leaf into $D$. That leaf would have exactly one neighbour outside $D$. Thus every $u_{v,i}$ belongs to $D$, as in the general observation about leaves in~\cite{Dettlaff2020}. Its two neighbours must consequently satisfy
\begin{equation}\label{eq:paired}
v\in D\quad\Longleftrightarrow\quad \ell_{v,i}\in D.
\end{equation}
Set $X=D\cap V(H)$. If neither end of $e$ lies in $X$, domination forces $w_e\in D$. If exactly one end lies in $X$, certification forces $w_e\notin D$. When both ends lie in $X$, $w_e$ is already dominated. Selecting it would add one vertex beyond those just counted. Thus
\begin{equation}\label{eq:lower}
 |D|\ge R+\sum_{v\in X}(r_v+1)+|E(H-X)|=R+f_{\mathbf b}(X).
\end{equation}

Let $X$ minimise $f_{\mathbf b}$, and write $N_H(v)$ and $d_H(v)$ for the neighbourhood and degree of $v$ in $H$. Removing $v\in X$ saves $b_v$ and uncovers exactly the edges from $v$ to neighbours outside $X$. Since the cost cannot fall,
\begin{equation}\label{eq:remove}
 0\le f_{\mathbf b}(X\setminus\{v\})-f_{\mathbf b}(X)
       =-b_v+|N_H(v)\setminus X|.
\end{equation}
Hence each $v\in X$ has degree at least $b_v\ge2$. We verify that $\Phi(X)$ defined in~\eqref{eq:canonical} is a certified dominating set. Each omitted original vertex or leaf has a neighbour $u_{v,i}$ in $\Phi(X)$, and each omitted $w_e$ has an end of $e$ in $X$. Thus $\Phi(X)$ dominates. Both neighbours of a chosen $u_{v,i}$ have the same status by construction. A chosen leaf has no outside neighbour, and a chosen $w_e$ has two. A chosen original vertex $v$ has exactly $d_H(v)$ outside neighbours, one inserted vertex on each original incident edge. Inequality~\eqref{eq:remove} shows that there are at least two. This proves certification, and $|\Phi(X)|=R+f_{\mathbf b}(X)$ proves~\eqref{eq:reduction}.

If $D$ is minimum, \eqref{eq:reduction} and \eqref{eq:lower} force $X=D\cap V(H)$ to minimise $f_{\mathbf b}$, with no extra $w_e$ in $D$. Thus $D=\Phi(X)$. Conversely, $\Phi(X)\cap V(H)=X$, so distinct minimisers yield distinct sets.
\end{proof}

A choice of $X$ with higher cost need not give a certified set. For a single base edge, choose just one end. The middle of each arm at that end is marked, but the vertex inserted into the base edge is unmarked. The chosen end therefore has exactly one neighbour outside $\Phi(X)$.

Let $\mathbf 2$ denote the vector of constant value two. For a star with $h\ge1$ outer vertices and $r_v=1$, removing an outer vertex from $X$ saves two units and uncovers at most one edge. An optimum therefore chooses either no vertex or just the centre, at costs $h$ and $2$. This gives $\cer(G(H))=h+1+\min\{h,2\}$, including the star formula of~\cite[Theorem 3.2]{Durai2021} for $h\ge2$.

For ordinary domination we can mark the $R$ arm middles and then choose base vertices to reach the remaining inserted vertices. A \emph{vertex cover} of $H$ contains at least one end of every edge. Write $\tau(H)$ for its minimum size. In Figure~\ref{fig:start}(a) the central square covers both base edges.
\begin{proposition}\label{prop:ordinary}
For the same construction, $\gamma(G(H,\mathbf r))=R+\tau(H)$.
\end{proposition}
\begin{proof}
A dominating set contains at least one vertex from each pair $\{u_{v,i},\ell_{v,i}\}$. If $X$ is its set of original vertices, it also contains $w_e$ for every $e\in E(H-X)$. Adding one end of each such edge to $X$ gives a vertex cover of size at most $|X|+|E(H-X)|$. The dominating set therefore has size at least $R+\tau(H)$. Conversely, all $u_{v,i}$ together with a minimum vertex cover dominate $G(H,\mathbf r)$.
\end{proof}

The edges of $H$ form a \emph{matching} if they are pairwise disjoint.
\begin{corollary}\label{cor:equality}
For every base $H$ and every choice of $r_v\ge1$,
\[
 \gamma(G(H,\mathbf r))=\cer(G(H,\mathbf r))
 \quad\Longleftrightarrow\quad E(H)\text{ is a matching}.
\]
In the equality case the set of all inserted vertices is the unique minimum certified dominating set.
\end{corollary}
\begin{proof}
For each $X\subseteq V(H)$, adjoining to $X$ one end of every edge of $H-X$ gives a vertex cover of $H$. Since $b_v=r_v+1\ge2$,
\[
 f_{\mathbf b}(X)\ge 2|X|+|E(H-X)|\ge |X|+\tau(H).
\]
By Theorem~\ref{thm:reduction} and Proposition~\ref{prop:ordinary}, equality of the two domination numbers is equivalent to $\min_X f_{\mathbf b}(X)=\tau(H)$. The inequality forces every minimiser in that case to be $X=\varnothing$, so $\tau(H)=f_{\mathbf b}(\varnothing)=|E(H)|$. If two edges meet, their common end covers both, and one end of each remaining edge completes a cover of size at most $|E(H)|-1$. If the edges are pairwise disjoint, every cover needs one vertex per edge, so $\tau(H)=|E(H)|$ and the empty choice attains it. The bijection in Theorem~\ref{thm:reduction} now gives uniqueness, and $\Phi(\varnothing)$ consists of all inserted vertices.
\end{proof}

For connected $H$ the criterion reads $H=K_1$ or $H=K_2$, as in Miotk~\cite[Corollary 2.1 and Theorem 2.2]{Miotk2025}. For every base the number of extra marks required by certification is $\min_X f_{\mathbf b}(X)-\tau(H)$. For instance, for a path base on $n$ vertices with one leaf each, $\tau(H)=\lfloor n/2\rfloor$ and Corollary~\ref{cor:counts} gives a difference of $\lceil n/2\rceil-1$. Thus the extra cost can grow even for a base of maximum degree two.

\section{Finding and listing minimum sets on bipartite bases}
\label{sec:flow}

A \emph{simple $\mathbf b$-matching} is an edge set $M\subseteq E(H)$ with at most $b_v$ edges incident with each vertex $v$. Write $\nu_{\mathbf b}(H)$ for its maximum size and $\nu_{\mathbf 2}(H)$ for constant bounds of two. For every $X\subseteq V(H)$ and every such $M$,

\begin{equation}\label{eq:weak}
 |M|\le \sum_{v\in X}b_v+|E(H-X)|=f_{\mathbf b}(X).
\end{equation}
The first term bounds the number of edges of $M$ incident with $X$, and $H-X$ contains all remaining edges of $M$. Equality in~\eqref{eq:weak} certifies the optimality of $X$.

Assume for the rest of this section that $H$ is bipartite with classes $A,B$. Construct a network with source $s$, sink $t$ and one vertex for each base vertex. Add arcs $s\to a$ of capacity $b_a$ for $a\in A$ and $z\to t$ of capacity $b_z$ for $z\in B$. Each base edge $az$ gives a \emph{middle arc} $a\to z$ of capacity one. Write $S$ for the source side of an $s$--$t$ cut.

\begin{theorem}\label{thm:flow}
For every bipartite base $H$,
\begin{equation}\label{eq:flow}
 \cer(G(H,\mathbf r))=R+\nu_{\mathbf b}(H).
\end{equation}
The minimum cuts of the network above are in bijection with the minimum certified dominating sets of $G(H,\mathbf r)$. A minimum cut with source side $S$ gives the set $\Phi(X)$ for
\begin{equation}\label{eq:cutmap}
 X=(A\setminus S)\cup(B\cap S).
\end{equation}
\end{theorem}

\begin{proof}
Since the capacities are integral, the network admits an integral maximum flow~\cite[Corollary 10.3a]{Schrijver2003}. In any integral flow the middle arcs carrying one unit form a $\mathbf b$-matching of size equal to the flow value. Conversely, each $\mathbf b$-matching $M$ gives a flow of value $|M|$ by sending one unit along the path $s,a,z,t$ for every $az\in M$. Thus the maximum flow value is $\nu_{\mathbf b}(H)$.

For a cut with source side $S$, put $A_S=A\cap S$ and $B_S=B\cap S$. Adding the capacities of the crossing arcs at the source, at the sink and between $A$ and $B$ gives
\[
 \sum_{a\in A\setminus A_S}b_a+\sum_{z\in B_S}b_z+
 |\{az\in E(H)\mid a\in A_S,\ z\in B\setminus B_S\}|.
\]
This is $f_{\mathbf b}(X)$ for $X=(A\setminus A_S)\cup B_S$. Conversely, every $X$ determines a unique cut with source side $\{s\}\cup(A\setminus X)\cup(B\cap X)$. The max-flow min-cut theorem~\cite{Ford1956} now gives $\min_X f_{\mathbf b}(X)=\nu_{\mathbf b}(H)$, the classical bipartite $\mathbf b$-matching identity~\cite[Theorem 21.4]{Schrijver2003}. Composing the cut correspondence with Theorem~\ref{thm:reduction} proves both assertions.
\end{proof}

\begin{figure}[!ht]
\centering
\begin{tikzpicture}[x=1cm,y=1cm,>=Stealth,
  vertex/.style={circle,draw=black,line width=.72pt,fill=white,minimum size=19pt,inner sep=1pt,font=\small},
  arc/.style={->,line width=.78pt,shorten >=1pt},
  amount/.style={fill=white,inner sep=1.3pt,font=\small},
  boundary/.style={densely dashed,line width=.7pt,draw=black!70}]
  \draw[boundary] (3.78,-1.08)--(3.78,1.16);
  \draw[boundary] (7.28,-1.08)--(7.28,1.16);
  \node[above,font=\small] at (3.78,1.16) {Cut before $v_2$};
  \node[above,font=\small] at (7.28,1.16) {Cut after $v_2$};
  \node[vertex] (source) at (0,0) {$s$};
  \node[vertex] (u) at (2.0,.83) {$v_1$};
  \node[vertex] (z) at (2.0,-.83) {$v_3$};
  \node[vertex] (v) at (5.7,0) {$v_2$};
  \node[vertex] (sink) at (8.7,0) {$t$};
  \draw[arc] (source)--node[amount,above,sloped] {$1/2$}(u);
  \draw[arc] (source)--node[amount,below,sloped] {$1/2$}(z);
  \draw[arc] (u)--node[amount,pos=.72,above,sloped] {$1/1$}(v);
  \draw[arc] (z)--node[amount,pos=.72,below,sloped] {$1/1$}(v);
  \draw[arc] (v)--node[amount,pos=.28,above] {$2/2$}(sink);
\end{tikzpicture}
\caption{Two minimum cuts for the example in Figure~\ref{fig:start}. The end squares $v_1,v_3$ form $A$ and the middle square $v_2$ forms $B$. Arc labels give the flow followed by the capacity. The cut before $v_2$ crosses two arcs of capacity one and gives $X=\varnothing$, as in Figure~\ref{fig:start}(c). The cut after $v_2$ crosses one arc of capacity two and gives $X=\{v_2\}$, as in Figure~\ref{fig:start}(b). The flow of value two certifies both cuts.}
\label{fig:cuts}
\end{figure}
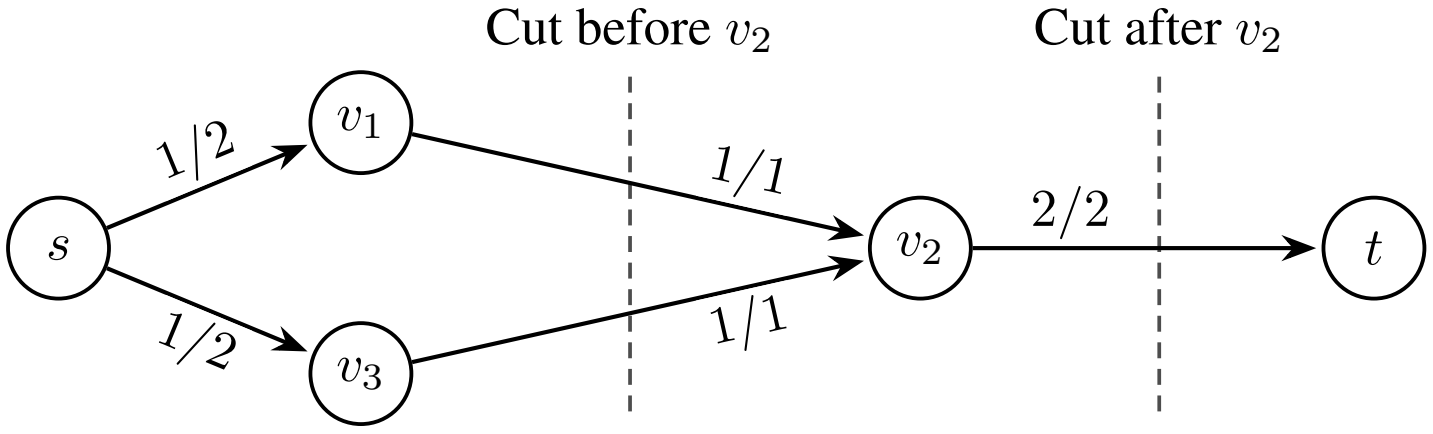

For the three original vertices in Figure~\ref{fig:start}, the two cuts of capacity two in Figure~\ref{fig:cuts} give the two sets of size five. More generally, a certified dominating set $D$ and a $\mathbf b$-matching $M$ with $|D|=R+|M|$ form an \emph{optimality certificate}. One can check the two sets directly. By~\eqref{eq:lower} and~\eqref{eq:weak}, every certified dominating set has at least $R+|M|$ vertices, so $D$ is minimum. Theorem~\ref{thm:flow} ensures such a pair exists on every bipartite base.

\paragraph{Finding one set.}
The input is the explicit graph $G(H,\mathbf r)$ with labels identifying the base, its pendant arms and the vertex inserted into each base edge. Its $n+2R+m$ vertices and $2(R+m)$ edges have adjacency-list size $O(n+m+R)$. The network has $n+2$ vertices, $n+m$ arcs and maximum flow value at most $m$. Starting from zero, at most $m$ integral augmentations suffice, each with a path search taking $O(n+m)$ time. A final residual search from $s$ gives a minimum cut~\cite[Section 10.4]{Schrijver2003}. Recovering $\Phi(X)$ via~\eqref{eq:cutmap} and~\eqref{eq:canonical} takes $O(n+m+R)$ time. Including input and output, we therefore find one minimum set in $O((m+1)(n+m)+R)$ time.

\paragraph{All minimum cuts from one flow.}
Fix a maximum flow. A source side $S$ gives a minimum cut exactly when no residual arc leaves it~\cite{Picard1980}. Contract the strongly connected components of the residual graph to obtain a directed acyclic graph. A minimum source side is a union of components closed under successors. Components reachable from the component of $s$ must be included, and components that reach the component of $t$ must be excluded. These two classes are disjoint. Call the remaining components \emph{free}. Adding any successor-closed subset of the free components to the forced source components gives one minimum cut. Order the free components by $C\preceq C'$ when $C'$ can reach $C$. The admissible subsets are exactly the downward-closed sets, or \emph{order ideals}, of this order. Hence the number of its ideals is the number of minimum certified sets.

Union and intersection preserve successor closure. Through~\eqref{eq:cutmap}, this gives the minimum-cut lattice on the optimal choices $X$, ordered by reverse inclusion on $A$ and by inclusion on $B$. In particular, the meet takes the union on $A$ and the intersection on $B$, and the join takes the opposite operations.

\paragraph{Listing all sets.}
Process the free components in reverse topological order, so all successors have already been decided. A component can always be omitted. It may also be included if all its free out-neighbours are included. Explore both admissible choices depth first. Each partial choice extends to a solution by omitting all still undecided components, and each complete choice yields a different minimum set by~\eqref{eq:cutmap}. Between successive outputs the search retraces at most one root-to-leaf path and descends at most one more. At each level it scans the outgoing list of its component at most a constant number of times, so the total work on these two paths is $O(n+m)$. Expanding the component choices and writing $\Phi(X)$ costs $O(n+m+R)$. The decomposition and its topological ordering take $O(n+m)$ time after the flow computation. Hence the time to the first explicit set is $O((m+1)(n+m)+R)$, and the delay between outputs and the time to termination after the last output are $O(n+m+R)$.

The forcing-arc method used in Section~\ref{sec:verification} fixes the sides of individual base vertices in a prescribed order. Let $\lambda\le m$ be the original minimum cut capacity. To force a vertex $v$ onto the source side, increase the capacity on $s\to v$ by $m+1$, starting from zero if the arc is absent. Use $v\to t$ in the same way to force $v$ onto the sink side. A partial assignment extends to a minimum cut exactly when the modified network still has minimum cut capacity $\lambda$. A flow test can stop once its value exceeds $\lambda$, so it takes $O((m+1)(n+m))$ time. A depth-first traversal tests at most $O(n)$ assignments per delay interval, since every retained branch reaches an output. Including the time to write the set, its delay is $O(n(m+1)(n+m)+R)$.

\paragraph{Forests with one leaf per base vertex.}
For a forest $T$, let $\pc(T)$ be the minimum number of vertex-disjoint paths covering all its vertices. Single-vertex paths are allowed.

\begin{corollary}\label{cor:trees}
For every forest $T$ on $n\ge1$ vertices, $\cer(G(T))=2n-\pc(T)$.
\end{corollary}
\begin{proof}
A forest is bipartite. Any edge set of degree at most two in a forest forms disjoint paths, with unused vertices taken as singletons. A cover of $n$ vertices by $p$ paths uses $n-p$ edges. Conversely, an edge set of size $n-p$ and degree at most two gives a cover by $p$ paths. Thus $\nu_{\mathbf 2}(T)=n-\pc(T)$, and~\eqref{eq:flow} gives the assertion since $R=n$.
\end{proof}
Goodman and Hedetniemi~\cite{Goodman1974} gave a tree algorithm for the equivalent Hamiltonian completion problem. Kundu~\cite{Kundu1976} gave a linear-time implementation, and Franzblau and Raychaudhuri~\cite{Franzblau2002} give a proof of correctness. Applying the algorithm to each component evaluates $\cer(G(T))$ in $O(n)$ time. Raczek and Miotk~\cite[Theorem 1]{Raczek2024} give a linear-time algorithm for certified domination on any tree. They also interpret certification in a fire-safety water network~\cite[conditions 2 and 3]{Raczek2024}.

\section{When all inserted vertices form a minimum set}

In Figure~\ref{fig:start}(c) the five marks are exactly the inserted vertices. When does this choice work best on a general base? Starting with $X=\varnothing$, choosing one base vertex $v$ costs $b_v$ and saves one unit for each base edge at $v$. If we choose both ends of an edge, its cost can be saved only once. Write $H[X]$ for the subgraph induced by $X$. Counting the edges with an end in $X$ gives
\begin{equation}\label{eq:degreeidentity}
 f_{\mathbf b}(X)=m+\sum_{v\in X}\bigl(b_v-d_H(v)\bigr)+|E(H[X])|.
\end{equation}
Indeed, $\sum_{v\in X}d_H(v)$ counts the edges inside $X$ twice and all other edges incident with $X$ once. Subtracting that sum from $m$ and adding $|E(H[X])|$ leaves $|E(H-X)|$.

\begin{theorem}\label{thm:degree}
The set $\Phi(\varnothing)$ of all inserted vertices is a minimum certified dominating set if and only if $d_H(v)\le b_v$ for every base vertex $v$. Suppose these inequalities hold and let $Z=\{v\in V(H)\mid d_H(v)=b_v\}$. The minimum certified dominating sets are precisely $\Phi(X)$ for the independent vertex sets $X$ in $H[Z]$. In particular, $\Phi(\varnothing)$ is the unique minimum set if and only if every inequality is strict.
\end{theorem}
\begin{proof}
With all $R+m$ inserted vertices marked, each omitted vertex has a marked neighbour and each marked vertex has two unmarked neighbours. If $d_H(v)>b_v$, the singleton $\{v\}$ has cost $m+b_v-d_H(v)<m$, so Theorem~\ref{thm:reduction} gives a smaller minimum. Otherwise all terms after $m$ in~\eqref{eq:degreeidentity} are nonnegative. Their sum vanishes precisely when $X\subseteq Z$ and $E(H[X])$ is empty. Apply Theorem~\ref{thm:reduction}. A nonempty $Z$ provides a singleton choice in addition to $\varnothing$. When $Z$ is empty only $\varnothing$ is possible.
\end{proof}

In Figure~\ref{fig:start} only the middle square has degree equal to its cost of two. Thus $Z=\{v_2\}$. Choosing no square gives panel~(c), and choosing $v_2$ gives panel~(b). With one leaf per vertex, the all-inserted set has size $n+m$ and is minimum precisely when every base degree is at most two. This recovers the upper bound and equality condition of Durai Raj et al.~\cite[Theorems 3.6 and 3.8]{Durai2021} for connected bases. We can now count all minimum sets for path and cycle bases. For any graph $J$, let $\mc(J)$ be the number of distinct minimum certified dominating vertex sets of $J$. We count different vertex subsets separately even when one can be obtained from another by renaming the vertices. Write $P_n$ and $C_n$ for the path and cycle on $n$ vertices, respectively. Write $F_n$ and $L_n$ for the Fibonacci and Lucas numbers, with $F_0=0$ and $F_1=1$.

\begin{corollary}\label{cor:counts}
For $n\ge1$,
\[
 \cer(G(P_n))=2n-1,\qquad \mc(G(P_n))=F_n.
\]
For $n\ge3$,
\[
 \cer(G(C_n))=2n,\qquad \mc(G(C_n))=F_{n-1}+F_{n+1}=L_n.
\]
\end{corollary}
\begin{proof}
For $n=1$ the path base has $Z=\varnothing$, giving one minimum set of size one. For $n\ge2$, the $n-2$ internal path vertices form $Z$. Let $I_j$ count the independent subsets of a path on $j$ vertices, with $I_0=1$ and $I_1=2$. For $j\ge2$, excluding an end leaves $j-1$ available vertices and including it leaves $j-2$. Hence $I_j=I_{j-1}+I_{j-2}=F_{j+2}$, and $I_{n-2}=F_n$. In a cycle every vertex belongs to $Z$. Exclude a fixed vertex to obtain $I_{n-1}$ choices, or include it and exclude its two neighbours to obtain $I_{n-3}$. This gives $F_{n+1}+F_{n-1}=L_n$. Both minimum sizes follow from $R+m$, recovering the path and cycle values of~\cite[Theorems 3.4 and 3.5]{Durai2021} in their stated ranges.
\end{proof}

\section{The difficulty of finding and counting optima}
\label{sec:complexity}

The constructed graph $G(H,\mathbf r)$ is always bipartite. Its original vertices and leaves form one class and its inserted vertices the other. Theorem~\ref{thm:flow} guarantees equality in~\eqref{eq:flow} when the base $H$ is bipartite. The lower bound~\eqref{eq:weak} remains valid on every base. For an odd cycle $C_n$ with one leaf per base vertex the bound is attained, since $\nu_{\mathbf 2}(C_n)=n$ and Corollary~\ref{cor:counts} gives $\cer(G(C_n))=2n$. How far below the true optimum can the bound fall?

Complete bases $K_n$ give an unbounded gap.
\begin{proposition}\label{prop:complete}
For $n\ge3$,
\[
 \cer(G(K_n))=3n-3,\qquad \mc(G(K_n))=\binom n2+\binom n3,\qquad \nu_{\mathbf 2}(K_n)=n.
\]
Consequently $\cer(G(K_n))-(n+\nu_{\mathbf 2}(K_n))=n-3$.
\end{proposition}
\begin{proof}
Let $c=|V(K_n)\setminus X|$ be the number of unchosen vertices. The cost is
\[
 f_{\mathbf 2}(X)=2(n-c)+\binom c2=2n-3+\frac{(c-2)(c-3)}2 .
\]
For integer $c$ between zero and $n$, the minimum is attained exactly at $c=2$ and $c=3$. Theorem~\ref{thm:reduction} gives the minimum size and the number of optimal sets. A cycle through all $n$ vertices supplies $n$ edges meeting each vertex twice. Summing the degree bounds yields $2|M|\le2n$ for every $\mathbf 2$-matching $M$. This proves the last identity.
\end{proof}

Schrijver~\cite[Theorem 33.1, p.~569]{Schrijver2003} expresses the maximum size of a $\mathbf b$-matching as a minimum over pairs of disjoint vertex sets. Restricting those pairs to partitions of $V(H)$ gives $\min_X f_{\mathbf b}(X)$. Allowing vertices outside both sets can lower this bound, as the complete-base example illustrates.

\paragraph{Finding a smallest set.}
Suppose each base vertex costs one less than its degree. In~\eqref{eq:degreeidentity}, choosing a vertex then saves one unit, while each edge with both ends chosen costs one. This relates the optimum to the largest size of an independent set.

All complexity bounds use the labelled input model of Section~\ref{sec:flow}.

Write $\alpha(H)$ for the independence number.
\begin{proposition}\label{prop:hardness}
Suppose $d_H(v)\ge3$ and $r_v=d_H(v)-2$ at every vertex. Then
\[
 \cer(G(H,\mathbf r))=R+m-\alpha(H).
\]
In particular, computing $\cer(G(H))$ is NP-hard even for planar cubic $H$. Given an integer $k$, deciding whether $\cer(G(H))\le k$ is NP-complete on this family.
\end{proposition}
\begin{proof}
Here $b_v=d_H(v)-1$, so~\eqref{eq:degreeidentity} gives $f_{\mathbf b}(X)=m-|X|+|E(H[X])|$. Selecting one end of every edge of $H[X]$ and deleting the selected ends from $X$ leaves an independent set of size at least $|X|-|E(H[X])|$. Thus $|X|-|E(H[X])|\le\alpha(H)$. A largest independent set $X$ gives equality because $|X|=\alpha(H)$ and $E(H[X])$ is empty. It follows that $\min_X f_{\mathbf b}(X)=m-\alpha(H)$, and Theorem~\ref{thm:reduction} gives the identity.

For cubic $H$ all $r_v=1$. To test whether $H$ has an independent set of at least a prescribed size, subtract that size from $n+m$ and use the result as the bound $k$ on $\cer(G(H))$. The displayed identity makes the two tests equivalent. The independent-set problem is NP-hard on cubic graphs~\cite{Alimonti2000}, even on 2-connected planar cubic graphs~\cite[Theorem 4.1(a)]{Mohar2001}. The corona construction has polynomial size. A proposed set of at most $k$ vertices is verified by checking domination and certification, so the decision problem belongs to $\mathrm{NP}$.
\end{proof}

Attaching pendant edges and subdividing edges preserve planarity. Thus a planar cubic base produces a planar bipartite graph $G(H)$ of maximum degree four, with leaves. It is the base $H$ whose bipartiteness matters for Theorem~\ref{thm:flow}. Dettlaff et al.~\cite{Dettlaff2020} previously proved hardness on leafless planar bipartite graphs of maximum degree at most three.

\paragraph{Counting all smallest sets.}
We use polynomial-time Turing reductions for exact counting~\cite{Arora2009}. The reduction from counting independent sets in bipartite graphs ($\#\mathrm{BIS}$) below is parsimonious.

\begin{proposition}\label{prop:counting}
Given $G(H,\mathbf r)$ with its construction labels, counting its minimum certified dominating sets is $\#\mathrm P$-complete for bipartite $H$ when the leaf multiplicities $\mathbf r$ are part of the input. The problem is $\#\mathrm P$-hard for general $H$.
\end{proposition}
\begin{proof}
Counting vertex covers in a bipartite graph is $\#\mathrm P$-complete~\cite{Provan1983}. Taking complements in the vertex set gives a bijection from covers to independent sets. Let $Q$ be a bipartite graph with at least one vertex whose independent sets are to be counted. First build the base $H$ by adjoining two leaves to every vertex of $Q$. These leaves belong to $H$ before the corona is constructed. Next specify how many leaves to attach at each base vertex. For each $v\in V(Q)$ use its degree in $Q$ to set $r_v=d_Q(v)+1$, giving $b_v=d_Q(v)+2=d_H(v)$. At each newly adjoined leaf of $H$ choose $r_v=1$, giving $b_v=2>d_H(v)=1$. Figure~\ref{fig:counting} shows the two stages for a single input edge.

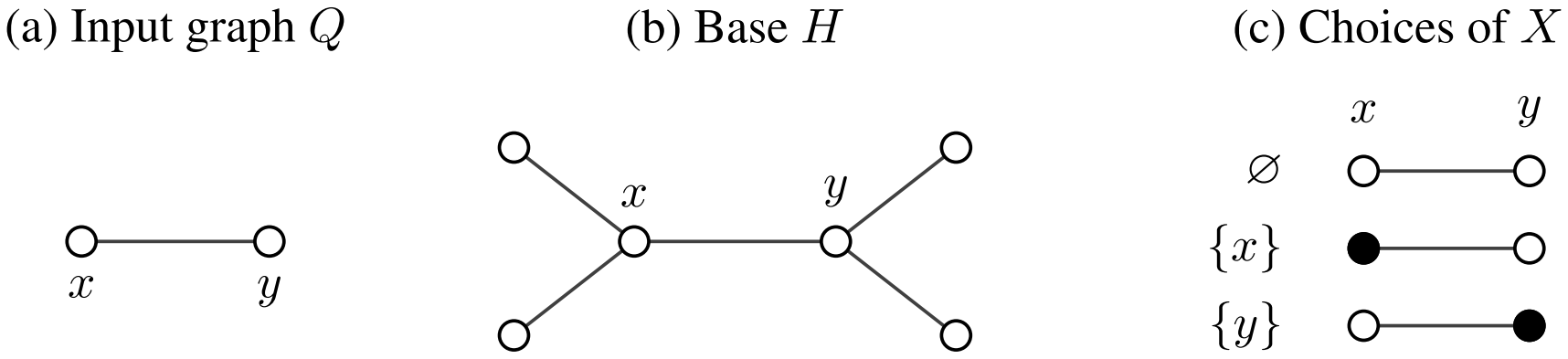
\begin{figure}[!htbp]
\centering
\begin{tikzpicture}[x=1cm,y=1cm,every node/.style={font=\small},
  vertex/.style={circle,draw=black,line width=.7pt,fill=white,inner sep=0pt,minimum size=6pt},
  edge/.style={line width=.7pt,draw=black!75}]
  \node at (1.1,1.53) {(a) Input graph $Q$};
  \node at (5.15,1.53) {(b) Base $H$};
  \node at (9.95,1.53) {(c) Choices of $X$};
  \draw[edge] (.42,0)--(1.78,0);
  \node[vertex,label=below:$x$] at (.42,0) {};
  \node[vertex,label=below:$y$] at (1.78,0) {};
  \draw[edge] (4.42,0)--(5.88,0);
  \foreach \height in {-.68,.68} {
    \draw[edge] (3.55,\height)--(4.42,0) (6.75,\height)--(5.88,0);
    \node[vertex] at (3.55,\height) {};
    \node[vertex] at (6.75,\height) {};
  }
  \node[vertex,label=above:$x$] at (4.42,0) {};
  \node[vertex,label=above:$y$] at (5.88,0) {};
  \node at (9.7,.94) {$x$}; \node at (10.9,.94) {$y$};
  \foreach \yy/\kind in {.51/0,-.05/1,-.61/2} {
    \draw[edge] (9.7,\yy)--(10.9,\yy);
    \node[vertex] at (9.7,\yy) {}; \node[vertex] at (10.9,\yy) {};
    \ifnum\kind=0 \node[anchor=east] at (9.25,\yy) {$\varnothing$};\fi
    \ifnum\kind=1 \node[anchor=east] at (9.25,\yy) {$\{x\}$};
      \node[vertex,fill=black] at (9.7,\yy) {};\fi
    \ifnum\kind=2 \node[anchor=east] at (9.25,\yy) {$\{y\}$};
      \node[vertex,fill=black] at (10.9,\yy) {};\fi
  }
\end{tikzpicture}
\caption{The input in (a) is the single edge $xy$ of $Q$. In (b) the four outer vertices already belong to the base $H$. To form $G(H,\mathbf r)$, attach $r_x=r_y=2$ leaves at $x,y$ and $r_v=1$ at each outer vertex, then subdivide every edge. In (c) the filled vertices show the three choices for $X$, namely $\varnothing$, $\{x\}$ and $\{y\}$. Each extends to one minimum set of size $R+m=8+5=13$ in the 27-vertex graph.}
\label{fig:counting}
\end{figure}

The base $H$ is bipartite. The vertices for which $b_v=d_H(v)$ are exactly the vertices of $Q$, and the edges of $H$ between them are exactly its original edges. By Theorem~\ref{thm:degree}, each independent subset of $Q$ yields precisely one minimum set in $G(H,\mathbf r)$, and every minimum set occurs. The construction preserves the count. Its size and construction time are linear in $|V(Q)|+|E(Q)|$, since the degrees in $Q$ sum to $2|E(Q)|$.

It remains to check membership in $\#\mathrm P$ on bipartite bases. Theorem~\ref{thm:flow} lets us compute the optimum size. A candidate set is recorded by one bit per vertex, equal to one precisely for chosen vertices. In polynomial time we can check its size, domination and certification. Each optimal set thus gives exactly one accepted witness. Since general bases include the bipartite ones, the hardness assertion follows as well.
\end{proof}

When $Q$ has no isolated vertices, one new base leaf per vertex is enough. Give each $v\in V(Q)$ multiplicity $r_v=d_Q(v)\ge1$ and each new base leaf multiplicity one. Again $Z=V(Q)$ in Theorem~\ref{thm:degree}. Two new base leaves work uniformly even when $Q$ has isolated vertices. The exact equality of counts also preserves every relative approximation to the answer, so approximate counting in this family is $\#\mathrm{BIS}$-hard under approximation-preserving reductions~\cite{Dyer2004}. The reduction uses variable multiplicities and leaves the complexity for $r_v=1$ undecided.

\section{Computational verification and data}\label{sec:verification}

We computed two quantities on each full constructed graph. One model minimised the size of an ordinary dominating set. The other imposed certification as well. In both models a variable taking value zero or one recorded whether each vertex was chosen. We compared the ordinary minimum with Proposition~\ref{prop:ordinary} and the certified minimum with Theorem~\ref{thm:reduction}. For the exhaustive base families our Python generator enumerated bit masks on the unordered pairs of vertices and kept one representative per orbit under all vertex permutations. The 1,288 test instances came from three groups.
\begin{itemize}
\item All 208 simple bases on one to six vertices, up to renaming the vertices, with $r_v=1$.
\item For each base on one to four vertices, taken up to renaming, we fixed its vertex labels and tested all assignments of leaf counts in $\{1,2,3\}$. This gave 1,020 instances.
\item A further 60 instances on seven to twelve base vertices with $r_v\in\{1,2,3,4\}$, generated with random seed 20261106. For each base we drew an edge probability uniformly from $[0.1,0.85]$ and sampled eligible edges independently. In the first 30 bases only edges across a randomly chosen split were eligible. Four of the other 30 bases were also bipartite.
\end{itemize}
In every case each model agreed with its respective formula. For example, on the graph of Figure~\ref{fig:start} the two comparisons give four for ordinary domination and five for certified domination. Some test instances occur in more than one group. In 60 small cases a separate checker enumerated subsets of the full graph in increasing order of size and tested domination and certification directly from the adjacency masks. It used neither the base formula nor the flow routine. We compared its entire family of minimum certified sets with the predicted family. All 764 instances with bipartite bases ($61+669+30+4$) passed the flow and cut checks.

A further 251 checks comprised 23 instances of the identity in Proposition~\ref{prop:hardness}, 13 counting constructions, 42 forests, 159 minimum-cut listings by the forcing-arc method, 13 stars and the one-vertex path. For each of the 13 counting constructions we enumerated subsets of the base to check the correspondence with independent sets of the input graph, and computed the optimum size independently on the full graph.

The recorded environment was Python 3.12.14, NumPy 2.3.5 and SciPy 1.17.0 with its bundled HiGHS 1.8.0 solver. The code, outputs and reproduction instructions are available at \url{https://github.com/mgalazka84/certified-domination-subdivided-coronas}, \href{https://github.com/mgalazka84/certified-domination-subdivided-coronas/tree/de8ab0afacfc4a7abfd955d5e32c6cde3e2dd40f}{commit \texttt{de8ab0afacfc}}.

\section*{AI disclosure}
We used an AI assistant to help develop the code for the computational checks in Section~\ref{sec:verification}.

\bibliographystyle{fundam}
\bibliography{references}

\end{document}